\documentclass[a4paper]{article} 
\usepackage{amsthm}
\usepackage{amssymb}
\usepackage{enumitem}
\newtheorem{thm}{Theorem}
\newtheorem{lem}[thm]{Lemma}
\newtheorem{de}[thm]{Definition}

\def\n{{\mathbb N}}
\def\N{{\mathbb N^+}}
\def\e{{\cal E}}
\def\u{{\cal U}}
\def\c{{\cal C}}

\def\d{{\cal D}}
\def\b{{\cal B}}
\def\g{{\cal G}}
\def\h{{\cal H}}
\def\nt{\noindent}
\def\piff{\leftrightarrow}

\def\lc{\lceil}
\def\rc{\rceil}

\def\lf{\lfloor}
\def\rf{\rfloor}
\def\ph{\varphi}
\def\v{\Vert}
\def\be{\begin{enumerate}}
\def\ee{\end{enumerate}}
\def\ar{\rightarrow}
\def\to{\rightarrow}
\def\Cal{\cal}
\def\es{\emptyset}

\begin{document}

\begin{center}
\bf{Encoding True Second-order Arithmetic in the Real-Algebraic Structure of Models of Intuitionistic Elementary Analysis}
\end{center}

\begin{center}
\bf{Miklós Erdélyi-Szabó}
\end{center}

\begin{abstract}
Based on the paper \cite{eszmjsl2} we show that true second-order arithmetic is interpretable over the real-algebraic structure of models of intuitionistic analysis built upon a certain class of complete Heyting algebras. 
\end{abstract}

\section{Introduction}

\nt The structures whose complexity is investigated in this paper are the real algebraic parts of models of intuitionistic second order arithmetic, models, where first order arithmetic and a structure of \textit{choice sequences} --- intuitionistically meaningful counterparts of sequences of natural numbers --- are interpreted. What "intuitionistically meaningful" means here (what is a choice sequence really) is an interesting topic in itself, outside the scope of the present paper. The interested reader may consult with eg. \cite{tr1}.  

The models here are based on complete Heyting algebras --- complete, bounded lattices with a binary operation $a\to b$ such that $c\wedge a\leq b$ if and only if $c\leq a\to b$. Heyting algebras correspond to intuitionistic  propositional logic in the same way Boolean algebras to classical propositional logic. In particular they serve as the structure of truth values: if a propositional sentence is an intuitionistic tautology, then it evaluates to the top element in every Heyting algebra. If the algebra in question is complete, this interpretation can be extended to intuitionistic predicate calculus, moreover there is a standard way to interpret choice sequences as special maps from the set of pairs of natural numbers to the algebra, $\xi(m,n)$ being the truth value of the statement that the $m$-th element of the sequence is $n$. The corresponding definitions are given in the next section.

The simplest model of intuitionistic real algebra based on a Heyting algebra (in this case the open set algebra of Baire space) is due to D. Scott. In \cite{scott} he defined a model where the elements are continuous functions from Baire space to the structure of reals. Moschovakis in \cite{mosc} defined a model for second order arithmetic (as described above) where the structure of reals, via a standard representation due to Vesley (again, this will be defined in the next section) agrees with Scott's interpretation.  Other models of this type were investigated for example by M.D. Krol in \cite{krol} and by P. Scowcroft in \cite{sco1} and in \cite{sco2}.

We are interested in the complexity of these structures. Since classical real algebra is a particularly nice theory, decidable with complete axiomatisation, it was hoped, that the intuitionistic models may also have nice properties. In the spirit of the Feferman-Vaught theorem one might have hoped that a reduction of the real-algebraic theory of Scott's model to some combination of the decidable classical theory of reals and some decidable topological structure is possible.  The first results were indeed about decidability. In \cite{scott2} Scott proved that the universal fragment of the order structure of his model is decidable. In the papers \cite{sco3} and \cite{sco4} Scowcroft showed that the validity in the model of certain $\forall\exists$-sentences of the language $L$ of ordered rings is also decidable. We proved the decidability of Scott's model restricted to the language of ordered $\mathbb Q$-vectorspaces in \cite{eszmjsl1} and that proof indeed used, via Rabin's theorem, the decidability of the underlying topological structure. But the full real algebraic structure turned out to be undecidable. There were results by Smory\'{n}ski (in \cite{sm}) and by Cherlin (in \cite{ch}) suggesting that this might be the case. Indeed, building on Cherlin's work, in \cite{eszmmlq} we were able to interpret true first order arithmetic in the $L$-theory of Scott's model. Then, in \cite{eszmjsl2} we extended this result to the classes of models defined in Scowcroft's papers \cite{sco1} and \cite{sco2}  and in Krol's paper \cite{krol}. In \cite{eszmjsl2} we interpreted true second order arithmetic in the $L$-theory of Scott's model, and also showed that Moschovakis' model  for second order arithmetic can be encoded in true second order arithmetic giving the exact complexity of the $L$-theory of Scott's model.
Here we prove the following theorem extending the results in \cite{eszmjsl2}.

\begin{thm}\label{mainth}
	True second-order arithmetic can be interpreted in the real-algebraic structure of models of intuitionistic analysis built on elements of a class of Heyting algebras (nice Heyting algebras of height $\omega$, to be defined below in Section \ref{nicealg}).
\end{thm}

\section{Basic notions}

Let ${\Cal H}=(H,\bot,\top,\wedge,\vee,\ar,\leq)$ be a complete Heyting algebra -- the {\it truth value algebra} of the model to be defined.
Infinite infimum and supremum will be denoted by $\bigwedge$ and $\bigvee$ 
respectively. 
We say that $A\in H$ is {\it complemented} if there is an element denoted by 
$A^c$ of $H$ such that $A\wedge A^c=\bot$ and $A\vee A^c=\top$. 
Note that if $A$ is complemented then $A^c=A\ar\bot$. $A\ar\bot$ is the 
{\it pseudocomplement} of $A$, denoted by $\neg A$. 
We say that two elements $U_1, U_2\in H$ are {\it disjoint} if 
$U_1\wedge U_2=\bot$. An element $U\in H$ is {\it dense} if $\neg\neg U = \top$.

Let $\omega$ denote the set of natural numbers. A {\it choice sequence}, that is a sequence of natural numbers, is represented in 
the model by a function $\xi:\omega\times\omega\ar H$ such that 
$\bigvee_m\xi(l,m)=\top$ and $\xi(l,m)\wedge\xi(l,n)=\bot$ 
for all $l$, $m$, $n$ with $m\not=n$. The element $\xi(l,m)$ will serve as the truth value of the 
statement that the $l$-th element of the corresponding sequence is $m$. The requirements on  $\xi(l,m)$ mean that there is a unique value at each $l$, even if we do not know what that element is. Note that from this follows that the elements $\xi(l,m)$ are complemented. Let $\Xi$ denote the set of these functions mapping the set of pairs of natural numbers into $H$.

For each such function $\xi$ we introduce a constant symbol $\hat\xi$. Then  
 $\xi(l,m)$ is the truth value of the 
statement that the $l$-th element of the sequence $\hat\xi$ is $m$, that is $\Vert\hat\xi(\hat l)=\hat m\Vert=\xi(l,m)$. 
 Let $\Xi$ denote the set of all choice sequences.

The  language $L_1$ we shall use is the one used in~\cite{sco1}. It contains 
two sorts of variables --- $x$, $y$, $z$, etc. ranging over the elements of 
$\omega$, and $\alpha$, $\beta$, etc. ranging over elements of $\Xi$.
There are also a constant $\hat m$ for each $m\in\omega$,  symbols for certain primitive recursive 
functions and relations defined on the elements of $\omega$ --- 
e.g. $|x-y|$, $\leq$, $2^x$ etc, and for each $\hat\xi$, $\hat\xi$ is a constant of type $\omega\to\omega$.
We also have the equality symbol $=$ to be used in atomic formulas of the form 
$t=t'$ or $\hat\xi(t)=t'$ where $t$ and $t'$ are terms of natural-number sort and 
$\xi\in\Xi$.
\medskip

Atomic sentences receive truth values as follows:
\medskip

\begin{enumerate}
\item $\Vert \hat m\leq \hat n\Vert = \left\{\begin{array}{ll} \top & 
\mbox{if $m\leq n$} \\ \bot & \mbox{if $m\not\leq n$}\end{array}\right.$
\medskip

\nt and similarly for other primitive-recursive relations. 
\medskip

\item Concerning choice sequences, we have:
\medskip

\nt $\Vert\hat\xi(\hat m)=\hat n\Vert=\xi(m,n)$.
\medskip
\end{enumerate}
\medskip

Arbitrary sentences $\ph$ receive truth values $\Vert\ph\Vert\in H$ in the usual way:
\medskip

\begin{enumerate}
\item $\Vert \ph_1\lor\ph_2\Vert =\Vert \ph_1\Vert \lor\Vert \ph_2\Vert$
\medskip

\item $\Vert \ph_1\land\ph_2\Vert =\Vert \ph_1\Vert \land\Vert \ph_2\Vert$
\medskip

\item $\Vert \ph_1\to\ph_2\Vert=\Vert \ph_1\Vert\to\Vert\ph_2\Vert$
\medskip

\item $\Vert\neg\ph\Vert =\Vert \ph\Vert\to\bot$
\medskip

\item $\Vert \exists x\ph(x)\Vert =\bigvee_{n\in \omega}\Vert \ph(\hat n)\Vert $
\medskip

\item $\Vert \forall x\ph(x)\Vert =\bigwedge_{n\in \omega}\Vert \ph(\hat n)\Vert $
\medskip

\item $\Vert \exists \alpha\ph(\alpha)\Vert =\bigvee_{\xi\in \Xi}\Vert \ph(\hat \xi)\Vert $
\medskip

\item $\Vert \forall \alpha\ph(\alpha)\Vert =\bigwedge_{\xi\in \Xi}\Vert \ph(\hat \xi)\Vert $
\end{enumerate}
\medskip

\nt A sentence $\psi$ is true in the model just in case $\Vert \psi\Vert =\top$.
\medskip

In~\cite[pages 134--135]{kv} Vesley considers a species $R$ of {\it real-number generators}: for $\theta: \omega\to\omega$,  $\theta\in R$ 
if and only if the sequence $2^{-x}\theta(x)$ ($x\in\omega$) of diadic fractions is a Cauchy-sequence with
$\forall k\exists x\forall p |2^{-x}\theta(x)-2^{-x-p}\theta(x+p)|<2^{-k}$, that is 
if and only if $\forall k\exists x\forall p 2^k|2^p\theta(x)-\theta(x+p)|<2^{x+p}$.

Equality, ordering, addition and multiplication on $R$ are defined as follows ($\xi, \eta: \omega\to\omega$).
\be
\item $\xi=\eta$ if and only if $\forall k\exists x\forall p\; 2^k|\xi(x+p)-\eta(x+p)|<2^{x+p}$, 
\item $\xi<\eta$ if and only if 
$\exists k\exists x\forall p\; 2^k(\eta(x+p)\dot -\xi(x+p))\geq 2^{x+p}$ where $\dot -$ denotes truncated subtraction,
\item $(\xi+\eta)(x):=\xi(x)+\eta(x)$ and 
\item $(\xi\eta)(x):=\lf 2^{-x}\xi(x) \eta(x)\rf$.
\ee 

The following facts are also proved in~\cite{kv}. 
If $\xi$, $\eta\in R$ then $\xi+\eta\in R$ and $=$ is a congruence relation with respect to $<$ and $+$. 
Similar facts are true for multiplication as well (in the definition of multiplication we need the coefficient $2^{-x}$ to get the closure property, cf. also \cite[pages 20--21]{heyting}).
\medskip

Let us expand the language $L_1$ with a unary predicate symbol $R$ --- $R(\hat\xi)$ has the intended meaning that $\xi$ corresponds to , binary predicate symbols $=$ and $<$, 
and binary function symbols for addition and multiplication  on choice sequences. 
\medskip

\nt Using these definitions and the expanded language, we  create a real algebraic structure on elements of $\Xi$. First of all, the truth value of the statement that $\xi\in\Xi$ is a real number generator is (using obvious abbreviations):
\[ \Vert R(\hat\xi)\Vert:= \Vert\forall k\exists x\forall p\; 2^k|2^p\hat\xi(x)-\hat\xi(x+p)|< 2^{x+p}\Vert \]

\nt For $\xi, \eta\in\Xi$:
\[ \Vert\hat\xi=\hat\eta\Vert:=\Vert\forall k\exists x\forall p 2^k|\hat\xi(x+p)-\hat\eta(x+p)|<2^{x+p}\Vert, \] 
\[ \Vert\hat\xi<\hat\eta\Vert:=\Vert\exists k\exists x\forall p 2^k(\hat\eta(x+p)\dot -\hat\xi(x+p))\geq 2^{x+p}\Vert, \]
\[(\xi + \eta)(m,n) := \bigvee_{k+l=n}(\xi(m,k)\wedge\eta(m,l)),\] 
\[(\xi\eta)(m,n) := \bigvee_{kl = \lf 2^{-m} n\rf}(\xi(m,k)\wedge\eta(m,l))\] 

Then $\widehat{(\xi + \eta)}(\hat m)=\hat\xi(\hat m)+\hat\eta(\hat m)$ and $(\widehat {\xi \eta})(\hat m)=\lf 2^{-\hat m}\hat\xi(\hat m) \hat\eta(\hat m)\rf$ follow.

\medskip

These definitions can be extended readily to polynomials of choice sequences.
\medskip

A choice sequence $\xi\in\Xi$ is a {\it global real-number generator} just in case $\v R(\hat\xi)\v=\top$.
 Let $\g$ denote their set. $\g$ is closed under addition and multiplication. 
In what follows, elements of $\g$ will be denoted by $f$, $g$, $h$ etc. 

For each natural number $n$ there is a corresponding global real-number generator $f_n$ defined as follows: 
$f_n(l,m)=\top$ if $m=n2^l$ and $f_n(l,m)=\bot$ otherwise. Then 
\[ \v f_n f =\overbrace{f+\cdots+f}^{n}\v=\top. \]
If this does not cause any confusion, we shall denote $f_n\in\g$ by $n$. 

\nt Then $\g$ is a model for the language of ordered rings with addition and multiplication defined above where the interpretation of 
$0$ and $1$ is $f_0$ and $f_1$ respectively. Note that $=$ has the usual properties in the model, e.g.  $f=g\piff \neg(g<f\lor f<g)$,  $f=g\wedge\ph(f)\ar\ph(g)$ 
etc. have truth value $\top$. $f\not=g$ is defined as $f<g\vee g<f$, so $f=g\piff \neg f\not=g$. Finally note that in general $\neg f=g\not\ar f\not=g$.
 
In what follows a {\it base} of a Heyting algebra is a set of elements with the property that every element of the algebra is the supremum of a set of base elements.

If ${\cal H}$ has a base of complemented elements, then it is easy to see that quantification over reals in the corresponding model can be reduced to quantification over global real-number generators. I.e. in this case
\[ \v\exists\alpha (R(\alpha)\wedge\ph(\alpha))\v=\bigvee_{f\in\g}\v\ph(\hat f)\v\quad
\mbox{ and }\quad
\v\forall\alpha (R(\alpha)\ar\ph(\alpha))\v=\bigwedge_{f\in\g}\v\ph(\hat f)\v.\]

\section{Outline of the proof of Theorem \ref{mainth}}

\nt For the encoding of sets of natural numbers we shall generalize the following construction used in Scott's model in \cite{eszmmlq}. Let $\N$ denote the set of positive natural numbers. The encoding of some $W\subseteq \N$ with respect to some point $p$ of Baire space was done using a pair of continuous functions $f, g$ with the property that $n\in W$ if and only if each neighborhood of $p$ contains an open set where $nf = g$. To define such a pair of functions we used the following property of Baire space. For any point $p$ there are countably many disjoint sequences of clopen intervals converging to $p$. This property can be generalized, leading to the notion of nice Heyting algebras below. In a nice algebra each element is the join of a countable set of pairwise disjoint complemented elements and we have an analogue of the notion of convergence --- see Lemma \ref{t4}.1.

\begin{de}
	Let $h_1,h_2\in \g$ be global real number generators, $\h$ the Heyting algebra of the truth values of the model, $B\in \h$. A positive natural number $n$ is an \emph{NE-quotient} (non-excluded quotient) of $h_1,h_2$ with respect to $B$ if $\v\neg n \hat h_2=\hat h_1\v\leq B$.
\end{de}

\nt A pair $h_1, h_2^W\in \g$ encodes a subset $W$ of natural numbers with respect to some parameter $g\in \g$ if $W$ is the set of NE-quotients of $h_1,h_2^W$ with respect to $g\neq 0$. Note, that we can keep $h_1$ fixed in the sense that it depends only on $g$ and not on $W$. Also, $\v g\neq 0\v$ should be less then $\top$, otherwise $W=\N$. Lemma \ref{rng} and Lemma \ref{t5} below show that in the case of nice algebras this encoding can be done. So the translation of $\ph(\vec x, \vec S)$, a second-order formula on the language $L'=\langle 1,+,\times\rangle$ ($\vec x$ is the tuple of the first order, $\vec S$ is the tuple of the second order free variables) will be of an $L$-formula $\tilde\ph(\vec x, \vec v_S, y, u)$, where the free variables in $\vec x$ correspond to the free natural number variables in $\ph$, $\vec v_S$ corresponds to the free second order variables in $\ph$, $y$ corresonds to the parameter $g\in\g$ above and $u$ to $h_1$. In particular the translation of the second order atomic formula $x\in S$ will be $\neg xv_S=u\ar y\neq 0$. Now in general, if the variables $\vec x$ and $\vec S$ of $\ph$ are evaluated to $\vec a$ and $\vec W$ respectively and we have some fixed parameter $g$ as above, we will not have that  ${\mathbb N^+}\models\ph[\vec a, \vec W]$ if and only if  $\tilde\ph[\vec a, \vec h_2^W, g, h_1] = \top$, only the following will  be true (to be proved in Lemma \ref{ml}):
\be
\item If ${\mathbb N^+}\models\ph[\vec a, \vec W]$ then $\v\tilde\ph[\vec a, \vec h_2^W, g, h_1]\v \geq B$.
\item If ${\mathbb N^+}\not\models\ph[\vec a, \vec W]$ then $\v\tilde\ph[\vec a, \vec h_2^W, g, h_1]\v\leq A_g$.
\ee
where $A_g = \v g\neq 0\v<B$. For the inductive proof to go through, an extra condition on $A_g$ and $B$ is needed --- $A_g$ should be maximal in $B$, that is for any $C$ in the Heyting algebra if $A_g\leq C$ and $C\leq B$, then $C=A_g$ or $C=B$. From this follows that if $\v\tilde\ph[\vec a, \vec h_2^W, g, h_1]\v \not\geq B$, then $\v\tilde\ph[\vec a, \vec h_2^W, g, h_1]\v\leq A_g$. We can arrange this using the fact that in a nice Heyting algebra maximal elements do exist, see Definition \ref{nice}.3. To handle quantification over the natural numbers we shall use the $L$-definition of $\N$ found in \cite{eszmjsl1} (see Section \ref{ndef} below).

\medskip

\nt A second order $L'$ sentence $\ph$ will have a translation $\hat\ph$ such that
\be
\item If ${\mathbb N^+}\models\ph$, then $\v\hat\ph\v = \top$.
\item If ${\mathbb N^+}\not\models\ph$, then $\v\hat\ph\v = \bot$.
\ee
(see Theorem \ref{inter}). If ${\mathbb N^+}\models\ph$, then we know that $\v\tilde\ph[g]\v \geq B$ where $\v g\neq 0\v$ is maximal in $B$, so if we have an L-formula $\zeta(y)$ such that $\v g\neq 0\v < \v\zeta[g]\v$ and $\v\zeta[g]\v$ is the join of the elements $B$ with $\v g\neq 0\v$ being maximal in $B$ and $B\leq\v\zeta[g]\v$, then $\v\zeta[g]\ar\tilde\ph[g]\v = \top$ for all $g\in\g$, so $\v\forall y (\zeta(y)\ar\tilde\ph(y))\v = \top$. 
 It turns out, that the $L$-formula $\zeta(x)\equiv\forall y((y\not= 0\ar x\not= 0)\vee y\not= 0)$ has these properties. Now if ${\mathbb N^+}\not\models\ph$, then  $\v\tilde\ph[g]\v \leq \v g\neq 0\v$. It is also true (as we shall see), that if $\v g\neq 0\v$ is maximal (in $\top$), then $\v\zeta[g]\v=\top$ and from this we shall obtain that $\v\forall y (\zeta(y)\ar\tilde\ph(y))\v \leq \v\forall y (\zeta(y)\ar y\neq 0)\v= \bot$. So with $\hat\ph\equiv \forall y (\zeta(y)\ar\tilde\ph(y))$ we are done.

\medskip
\nt And now the details.

\section{Nice algebras}\label{nicealg}
 In what follows  $\dot{\bigvee}$ ( $\dot{\bigcup}$) denotes disjoint join (union) respectively.
 
\begin{de}\label{nice}
A Heyting algebra $\cal H$ is \emph{nice} if 
for any $g\in \g$ there is a subalgebra  ${\cal H}_1\leq\cal H$ containing the elements $g(l,m)$ with the following properties. 
\be
	
\item ${\cal H}_1$ has a base $\d$ of complemented elements $D\neq\bot$, such that in the partial order of the algebra it forms a tree of height $\mu$. We shall call $\mu$ the height of the algebra. Each base element $D\in\d$ has a level, an ordinal $\kappa<\mu$ such that $D$ has level $\kappa$ ($D\in \d_\kappa$) if and only if the following conditions hold.
\be
\item[(i)] $D\not\in \dot\bigcup_{\lambda<\kappa}\d_\lambda$
\item[(ii)] $\forall\lambda < \kappa \;\exists ! \, D_\lambda\in\d_\lambda$ such that $D<D_\lambda$
\item[(iii)] $\forall D'\in\d(D'\in\dot\bigcup_{\lambda<\kappa}\d_\lambda \mbox{ or } D'\wedge D=\bot \mbox{ or }  D'\leq D)$
\ee

\item If an element of ${\cal H}_1$ is the supremum of countably many pairwise disjoint elements, then it is the supremum of countably many pairwise disjoint complemented elements. 
\item An element $A\in {\cal H}_1$ is maximal if $A\neq\top$ and for any $B\in {\cal H}_1$ if $A\leq B\leq \top$, then $B=A$ or $B=\top$. Each $C\in\h_1$, $C\neq\top$ is contained in a maximal element.
\ee

\end{de}

\medskip
\nt In the next lemma we collect some simple facts about $\d$. 

\begin{lem}\label{base}
\be
\item Elements on the same level are pairwise disjoint. 
\item Let $D_i\in\d_{\lambda_i}$ ($i = 1,2$). If $\lambda_1 < \lambda_2$ and $D_1\wedge D_2 \neq\bot$, then $D_2<D_1$.\item Let $D\in \d_\nu$, $\d' = \{D'\in\d_{\nu+1}\;|\; D'<D\}$. If $\d'\neq\es$, let $D_1 = \bigvee\d'$. Then $D=D_1$.	
\item If $D_1\in\d_\nu$ and $D_1<D_2$ then there is some $\lambda<\nu$ such that $D_2\in\d_\lambda$.
\item For every $n\in\omega$ there is a finest pairwise disjoint cover $\c_n$ (that is $\dot{\bigvee} \c_n = \top$) from base elements such that $\d_n\subseteq \c_n$ and $\c_n\subseteq\dot\bigcup\{\d_k\;|\; k\leq n\}$.
\ee
\end{lem}
\begin{proof}
	\be
	\item Immediate from Definition \ref{nice}.1.{\it (iii)}.
	\item By Definition \ref{nice}.1.{\it (ii)} there is a unique $D_1'\in\d_{\lambda_1}$ such that $D_2<D_1'$, so if $D_1\wedge D_2 \neq\bot$, then $D_1\wedge D_1' \neq\bot$. Then from statement {\it 1.} of this lemma follows that $D_1=D_1'$.
	\item We have to show that $D \leq D_1$, the other direction is obvious. Assume that $D \not\leq D_1$, let $D'\in\d'$ and $C=D\wedge \neg D'$. Then there is a base element $D''\leq C$ such that $D''\not\leq D_1$. From $D''<D$ and $D''\not\leq D_1$ follows that $D''\in\d_\lambda$ for some $\lambda>\nu+1$. By Definition \ref{nice}.1.{\it (ii)} there is a unique $D_{\nu+1}\in\d_{\nu+1}$ with $D''<D_{\nu+1}$. $D\wedge D_{\nu+1}\neq\bot$ follows, so by statement {\it 2.}, $D_{\nu+1}<D$ and $D''\leq D_1$ follows, a contradiction.
	\item Follows from  statements {\it 1.} and {\it 2.}
	\item Follows from  Definition \ref{nice}.1.{\it (iii)} and statement {\it 3.} by induction on $n$. Start with $\d_\es$ and refine elements using  statement {\it 3.} whenever it is possible.
	\ee
\end{proof}

\begin{lem}\label{t4}
	\be
	\item	Let us assume that $\cal H$ is a complete Heyting algebra with a base described in the previous definition. Using the notation above assume that $B\neq\top$, $B\in \h_1$. Then there is a set 
	$\b=\{B_i : i\in I,\; B_i\neq\bot\}$ of pairwise disjoint complemented elements of $\h_1$ (base elements) such that $B=\bigvee_{i\in I}B_i$ and for every 
	$C\in \h_1$, if $C\vee B>B$ and $C\leq \neg\neg B$ ($B\wedge C$ is dense in $C$), then  there is some $i\in I$ with $B_i\leq C$. 
\item For every element $C$ of ${\h}_1$ there is a countably infinite set of pairwise disjoint elements $\u = \{U_n\;|\; n\in\N,\; U_n\neq\bot\}$ such that $C= \bigvee_{n\in \N}U_n$.   
\item If the algebra has height $\omega$, then requirement \textit{2} in the definition above follows from statement \textit{1.} in the following stronger form: any element $C$ of ${\cal H}_1$ is the supremum of countably many pairwise disjoint complemented elements. 
	\ee
\end{lem}

\begin{proof}
	\be
	\item
	For $\lambda<\mu$ ($\mu$ is the height of the tree as above) let $\b_\lambda=\{D\in \d_\lambda\,:\,D\leq B \mbox{ and }\forall\nu<\lambda,\;\forall E\in\b_\nu,\; E\wedge D=\bot\}$.
	
	\nt Let $\b=\dot\bigcup_{\lambda<\mu}\b_\lambda$. By definition $\bigvee \b\leq B$. For the other direction assume that there is some base element $D\in\d_\lambda$ such that $D\leq B$ and $D\not\in\b$. Then there are $\nu<\lambda$ and $E\in \b_\nu$ such that $D\wedge E\neq \bot$. Since $D\in\d_\lambda$, $\nu <\lambda$ and $E\in\d_\nu$, $D< E$. But then $D <\bigvee \b$. So $B=\bigvee\b$. 
	
	Now let $C\in \h_1$, $C\vee B>B$. Again there is some $D\in \bigcup_\lambda \d_\lambda$ such that $D\leq C$ but $D\not\leq B$.
	Then $D\not=\bot$ and since $D\leq C\leq \neg\neg B$,   
	$D\wedge B\not=\bot$. 
	So there is some $D'\in \d_j$ with $j<\kappa$ 
	minimal such that $D'\leq D\wedge B$. 
	
	\nt We claim that $D'\in \b_j$. Assume that for some $\nu<j$ and $E\in \b_\nu$ $E$ and $D'$ are not disjoint. Then by Lemma \ref{base}.2. $D'< E$. Then $D' < E\wedge D$, so $E\wedge D\neq\bot$. $E\leq D$ would contradict the minimality of $j$, so by Lemma \ref{base}. $D< E$, but then $E\not\leq B$ follows, a contradiction again. So $D'\in \b_j$ and $D'\leq C$ proving the claim.
	\item Use the construction from statement {\it 1.} below $C$ and partition the set $\b$ obtained into countably many disjoint sets $\b=\dot{\bigcup}\{\b_n\;|\; n\in\n\}$. Let $U_n = \bigvee \b_n$. Then the set   $\u = \{U_n\;|\; n\in\N\}$ has the required property. Note that since $\b$ is a set of pairwise disjoint elements, $\u$ is a set of pairwise disjoint, but not necessarily complemented elements.
	\item Here we use the results and notations of Lemma \ref{base}. Since $\c_n$ is a disjoint cover for every $n\in\omega$, the supremum $\dot{\bigvee} \c_n'$ of any subset $\c_n'\subseteq\c_n$ is complemented, if $\c_n'' = \c_n\setminus \c_n'$ then $\dot{\bigvee} \c_n'\;\dot{\vee}\;\dot{\bigvee} \c_n''=\top$ and $\dot{\bigvee} \c_n'\,\wedge\,\dot{\bigvee} \c_n''=\bot$. For $i\in\omega$ let  $\e_i=\{E\in\c_i\;|\; E\leq C\wedge \neg\dot{\bigvee}\{E_j\;|\;j<i\}$ and $E_i = \dot{\bigvee}\e_i$. Then, as a supremum of a subset of $\c_i$, $E_i$ is complemented. The set $\e = \{E_i\;|\;i\in\omega\}$ is a countable set of pairwise disjoint complemented elements. We claim that $C=\dot{\bigvee}\{E_i\;|\;i\in\omega\}$. By definition,  $\dot{\bigvee}\{E_i\;|\;i\in\omega\}\leq C$ is true. For the other direction, if $C\not\leq\dot{\bigvee}\{E_i\;|\;i\in\omega\}$ then there is a base element $D_k\in\d_k$ such that $D_k\leq C$ but $D_k\not\leq\dot{\bigvee}\{E_i\;|\;i\in\omega\}$, in particular for every $i\in\omega$ and $E\in\e_i$, $D_k\not\leq E$. If $i<k$ then, since $\c_i\subseteq\bigcup\{\d_j\;|\; j\leq i\}$, $E\not\leq D_k$. Thus, for every $i<k$ and $E\in\e_i$, $D_k\wedge E= \bot$, so $D_k\leq  C\wedge \neg\dot{\bigvee}\{E_i\;|\;i<k\}$. But then, since $\d_k\subseteq \c_k$, $D_k\in\e_k$, so  $D_k\leq\dot{\bigvee}\{E_i\;|\;i\in\omega\}$, a contradiction.
	\ee
\end{proof}

\nt {\it Example 1.}  Let $\kappa$ be any cardinal with the discrete topology, and ${\h}$ be the 
Heyting algebra of the open sets of 
$X=\, ^\omega\kappa$.   
Then ${\cal H}$ with ${\cal H}_1={\cal H}$ fulfills the requirements of Definition \ref{nice}.
Note that the open set algebra 
gives us Scott's model in the case of $\kappa=\omega$ (see \cite{scott}).
\medskip
\begin{proof}
	The height of the tree of base elements required in Definition \ref{nice}.1. is $\omega$. For $\sigma\in {{^n}\kappa}$ ($n\in\omega$) let $B_\sigma =\{p\in {{^\omega}\kappa}\;|\;\sigma\subset p\}$. Let $\d_n = \{B_\sigma\;|\;\sigma\in {{^n}\kappa}\}$ and $\d= \bigcup_{n\in\omega}\d_n$. For every $p\in{{^\omega}\kappa}$,  $U_p = {{^\omega}\kappa}\setminus \{p\}$ is a maximal element and $\bigwedge\{U_p\;|\;p\in {{^\omega}\kappa} \} = \bot$.
\end{proof}
\nt {\it Example 2.} Let again $\kappa$ be an infinite cardinal, but now let  
${\cal H}$ be the Heyting algebra of the open sets of 
$X=\, ^\kappa( ^\omega 2)$ with the product topology. For each $g\in \g$ 
there is a subalgebra  ${\cal H}_1$  isomorphic to the open-set algebra of $^\omega 2$ and containing the elements $g(m,n)$ --  the subalgebra of elements with support equal to the support of $g$ (see \cite{sco2}).  
Then ${\cal H}$ is nice,
this can be shown by using the isomorphism between ${\cal H}_1$ and the open-set algebra of $^\omega 2$ and the previous example.
Note that if $\kappa>\omega$ then these models are elementarily equivalent to Krol's model defined in \cite{krol}   (cf. \cite{sco2}). 

\medskip

\nt \textit{Note.} The results in \cite{eszmjsl2} were true for a third class of Heyting algebras, the algebras of the coperfect open sets of $X=\, ^\omega\kappa$.  In particular true first order arithmetic can be interpreted in the corresponding real algebras (see below). These Heyting algebras however have no maximal elements, so the proof of the interpretability of second order arithmetic below does not go through.

\medskip

\nt To ease the notation, from now on we use $n$ instead of $\hat n$ for the constant symbol corresponding to $n\in \omega$.

\medskip

\begin{de}\label{maindef}
 Let us assume that $B\neq\top$, $\neg B = \bot$ ($B$ is dense). Using the notation above, for each $W\subseteq \n$ we define a pair of encoding real number generators in a nice Heyting algebra $\cal H$, a pair $h_1$, $h_2^W$, such that $W$ is the set of NE-quotiens of $h_1$, $h_2^W$ with respect to $B$. Let the set $\b = \{B_i : i\in I\}$ have the properties as in Lemma \ref{t4}.1, in particular  $B=\bigvee_{i\in I}B_i$.  For every $i\in I$ let 
$\{U_i^n\not=\bot : n\in\N\}$ be a set of disjoint elements with 
$\bigvee_{n\in\N}U_i^n = B_i$ (using Lemma \ref{t4}.2)
and 
let $U^n=\bigvee_{i\in I}U_i^n$. Then the elements $U^n$ ($n\in\N$) are pairwise disjoint and $B=\bigvee_{i\in I}B_i=\bigvee_{i\in I}\bigvee_{n\in \N}U_i^n = \bigvee_{n\in \N}\bigvee_{i\in I}U_i^n = \bigvee_{n\in \N}U^n$.

Next, using Lemma \ref{t4}.3, let $\bigvee_{n\in\N} U^n=\bigvee_{i\in\omega} E_i$ 
where $\{E_i\}$ is a countable sequence of pairwise disjoint complemented elements. Let $W\subseteq \N$, $W\neq\es$, $F:\N\to W$ an onto function. Let

\medskip

$h_1(l,m)=\left\{\begin{array}{ll}(\bigvee_{i\leq l} E_i)^c & \mbox{if $m=0$} \\ E_i & \mbox{if $m=2^{l-i}$, $(0\leq i\leq l)$} \\ \bot & \mbox{otherwise,}\end{array}\right.$ 

\smallskip

$h_2^W(l,m)=\left\{\begin{array}{ll}(\bigvee_{i\leq l} E_i)^c & \mbox{if } m=0 \\ \bigvee \{E_i\wedge U^n : m=\lc {2^{l-i} \over F(n)}\rc,\; 0\leq i\leq l\} 
& \mbox{if $ m=\lc {2^{l-i} \over F(n)}\rc$ 
for some $n$ and $i$} \\ \bot & \mbox{otherwise.}\end{array}\right.$

\nt Note that  $m=\lc{k\over n}\rc$ 
($m$ is the least integer greater than or equal to the rational number $k/n$) 
is definable in our language as $k\leq mn\wedge mn<k+n$.

\medskip
\nt If $W = \N$ then we shall use the notation $h_2$ for $h_2^{\n}$ with the function $F$ being the identity function. 

\medskip

\nt For $W = \es$ let $h_2^{\es} = 0$.

\medskip

\nt Note that every element of the form $h_2^W(m,k)$ and $h_1(m,k)$ is in $\h_1$.

\end{de}

\nt In the following lemmas we extend and modify Lemma 3. in   \cite{eszmjsl2}.
\begin{lem}\label{rng}
	The functions $h_2^W$ and $h_1$ are real number generators (elements of $\g$), that is $\v R(\hat h_2^W)\v=\v R(\hat h_1)\v=\top$.
\end{lem}
\begin{proof}
We show only that $h_2^W\in\g$, $h_1\in\g$ is similar. 
First of all $h_2^W$ is a choice sequence, since $h_2^W(l,m)$ and $h_2^W(l,n)$ are obviously disjoint if $m\not=n$,  and 
$$\bigvee_{m\in\omega}h_2^W(l,m)=(\bigvee_{i\leq l} E_i)^c\vee\bigvee_{i\leq l}\bigvee_{n\in\N}( E_i\wedge U^n)=(\bigvee_{i\leq l} E_i)^c\vee\bigvee_{i\leq l}(E_i\wedge(\bigvee_{n\in\N}U^n))=$$
$$(\bigvee_{i\leq l} E_i)^c\vee\bigvee_{i\leq l}(E_i\wedge(\bigvee_{j\in\omega}E_j))=\top.$$

\nt Next we want to show that $\top = \Vert\forall k\exists x\forall p 2^k|2^p \hat h_2^W(x)-\hat h_2^W(x+p)|< 2^{x+p}\Vert$.
Fix $k\in\omega$ and let $x>k$. Then for all
$i\leq x$, $p\in\omega$ and  $n\in\N$,
\[E_i\wedge U^n\leq\v h_2^W(x+p)=\Big\lc {2^{x+p-i} \over F(n)}\Big\rc\v.\]  
Then 
\[E_i\wedge U^n\leq\v 2^{x+p-i}\leq \hat h_2^W(x+p) F(n)\wedge \hat h_2^W(x+p) F(n)\leq 2^{x+p-i} + F(n)\v \]
and 
\[E_i\wedge U^n\leq\v 2^{x+p-i}\leq 2^p \hat h_2^W(x) F(n)\wedge 2^p \hat h_2^W(x) F(n)\leq 2^{x+p-i} + 2^p F(n)\v \]
we have 
\[E_i\wedge U^n\leq\v 2^k|2^p \hat h_2^W(x)-\hat h_2^W(x+p)|<2^k(2^p+1)\v \wedge \v 2^k(2^p+1)\leq 2^{x+p}\v.\]  
Also, 
\[(\bigvee_{i\leq x}E_i)^c\leq\v\hat h_2^W(x)=0\v\wedge \v\hat h_2^W(x+p)\leq 2^{x+p-(x+1)}\v \wedge\v2^{x+p-(x+1)}=2^{p-1}\v\] 
for all $p$, so
\[(\bigvee_{i\leq x}E_i)^c\leq\bigwedge_{p\in\omega}\v 2^k|2^p \hat h_2^W(x)-\hat h_2^W(x+p)|\leq 2^{k+p-1}\v\wedge \v 2^{k+p-1}<2^{x+p}\v.\] From these 
\[\top\leq \Vert\forall k\exists x\forall p 2^k|2^p \hat h_2^W(x)-\hat h_2^W(x+p)|< 2^{x+p}\Vert\] follows.
\end{proof}

\nt Next we show that if $W\neq\emptyset$, then $W$ is the set of NE-quotients of $h_1,h_2^W$ with respect to $B$.
\begin{lem}\label{t5} Assume that $W\neq\emptyset$.
\be
\item $B = \bigvee_{n\in\N} U^n=\v \hat h_1\not=0\v$, and if $W\neq\emptyset$, $B = \v \hat h_2^W\not=0\v $
\item $U^n\leq\v F(n)\hat h_2^W=\hat h_1\v$
\item $\neg\bigvee_{n\in\N}\v F(n)\hat h_2^W=\hat h_1\v = \v \hat h_1=0\v = \v \hat h_2^W=0\v = \neg\bigvee_{n\in\N} U^n = \bot$
\item For all $k\in \N$, $\v\neg k \hat h_2^W= \hat h_1\v\leq B$ if and only if $k = F(n)$ for some $n\in\n$, that is $W$ is the set of NE-quotients of $h_1,h_2^W$ with respect to $B$. In particular for all $n\in \N$, $\v\neg n \hat h_2=\hat h_1\v\leq B$.
\ee
\end{lem}

\begin{proof}
\be
\item We claim that $\bigvee_{n\in\N} U^n=\v\hat h_1\not=0\v=\v\hat h_2^W\not=0\v$.

We show only that  $\bigvee_{n\in\N} U^n=\v \hat h_2^W\not=0\v$, 
$\bigvee_{n\in\N} U^n=\v\hat h_1\not=0\v$ is similar.
\medskip

\nt Since  $(\bigvee_{i\leq x+p}E_i)^c\leq\v\hat h_2^W(x+p)=0\v$, 
$\v 2^k\hat h_2^W(x+p)\geq 2^{x+p}\v\leq \bigvee_{i\leq x+p}E_i.$
\medskip

\nt From this follows that  
\[\v\hat h_2^W\not=0\v=
\bigvee_{k\in\omega}\bigvee_{x\in\omega}\bigwedge_{p\in\omega}\v 2^k\hat h_2^W(x+p)\geq 2^{x+p}\v\leq 
\bigvee_{k\in\omega}\bigvee_{x\in\omega}\bigwedge_{p\in\omega}\bigvee_{i\leq x+p}E_i=\]
\[\bigvee_{k\in\omega}\bigvee_{x\in\omega}\bigvee_{i\leq x}E_i=
\bigvee_{k\in\omega}\bigvee_{x\in\omega}E_x=\bigvee_{x\in\omega}E_x=\bigvee_{n\in\N} U^n.\]

\nt On the other hand for $n\in\N$ and $i\in\omega$ fixed, if $F(n)<2^y$ and 
$x=k=y+i$, then for all $p\in\omega$, 
\[E_i\wedge U^n\leq\v 2^k\hat h_2^W(x+p)= 2^k\Big\lc {2^{x+p-i} \over F(n)}\Big\rc\v\wedge 
\v2^k\Big\lc {2^{x+p-i} \over F(n)}\Big\rc > 2^{k+x+p-i-y}\v\wedge \]
\[\v 2^{k+x+p-i-y}= 2^{x+p}\v.\]
From this  $\bigvee_{n\in\N}U^n\leq \v\hat h_2^W\not=0\v$ follows.
\item We claim that for all $n\in\N$ and $i\in\omega$, 
$E_i\wedge U^n\leq\v F(n)\hat h_2^W=\hat h_1\v$. Since 
$U^n=\bigvee_{i\in\omega}(E_i\wedge U^n)$, from this follows that 
$ U^n\leq\v F(n)\hat h_2^W=\hat h_1\v$ as claimed.

If $i\leq l$ then 
\[E_i\wedge U^n\leq\v \hat h_2^W(l)=\Big\lc{ 2^{l-i}\over F(n)}\Big\rc\v\wedge \v \hat h_1(l)=2^{l-i}\v,\]
so for all $k\in\omega$, if $x>k$, $x>i$ and 
$2^x>F(n) 2^k$, then for all $p\in\omega$,
\[E_i\wedge U^n\leq\v 2^k|F(n)\hat h_2^W(x+p)-\hat h_1(x+p)|<F(n)2^k\v \wedge \v F(n)2^k<2^{x+p}\v.\] 
From this the statement follows.

\item From statements {\it 1.} and {\it 2.} $\neg\bigvee_{n\in \N}\v F(n)\hat h_2^W=\hat h_1\v= \v\hat h_1=0\v= \v\hat h_2^W=0\v= 
\neg\bigvee_{n\in\N}U^n=\neg B = \bot$ follows.

\item First we show that for all $n\in \N$ $\v\neg F(n)\hat h_2^W=\hat h_1\v\leq B$.
Otherwise $\v\neg F(n)\hat h_2^W=\hat h_1\v\vee B>B$, so, since $B$ is dense, by Lemma \ref{t4} $B_i\leq \v\neg F(n)\hat h_2^W=\hat h_1\v$ for some $i\in I$. 
Thus $U_i^n\leq\v\neg F(n)\hat h_2^W=\hat h_1\v$, but  $U_i^n\leq U^n\leq\v F(n)\hat h_2^W=\hat h_1\v$ by statement {\it 2.}, a contradiction.
\medskip

\nt Now let us assume that $k\not\in W$. Then $\v k\hat h_2^W =\hat h_1\v \wedge \bigvee_{n\in\n}\v F(n)\hat h_2^W = \hat h_1\v = \bot$, so $\v k\hat h_2^W =\hat h_1\v\leq \neg\bigvee_{n\in\n}\v F(n)\hat h_2^W = \hat h_1\v = \bot$ by statement {\it 3.}, so $\v\neg k \hat h_2^W = \hat h_1\v = \top$ and thus $k$ is not an NE-quotient.
\ee
\end{proof}

\nt Since the proof uses the construction above, we include here a lemma about maximal elements (to be used in Lemma \ref{ml} and in our main theorem, Theorem \ref{inter}).
\begin{lem}\label{maxrng}
	For any maximal element $B\in\h_1$ there is $g\in\g$ such that $B = \v \hat g\not=0\v$.
\end{lem}
\begin{proof}
	We claim that $B$ is dense, so by Lemma \ref{t5}.1 the real number generator $h_1$ has the required property. Assume not, then $\bot<\neg B$ and by Lemma \ref{t4}.2 there is $D\in H$ such that $\bot\neq D<\neg B$. Then $B< B\vee D < \top$, contradicting the maximality of $B$.
\end{proof}

\nt To handle the case when $W=\es$, we need the following obvious fact.
\begin{lem}\label{es}
If $W = \es$, $\v\neg k\hat h_2^{\es} = \hat h_1\v = \top$ for every $k\in\N$. 
\end{lem}
\begin{proof}
By definition $\v \hat h_2^{\es}=0\v=\top$, so $\v k\hat h_2^{\es}=\hat h_1\v \leq \v \hat h_1=0\v=\bot$ and $\v\neg k\hat h_2^{\es}=\hat h_1\v =\top$. 
\end{proof}

\nt Additional facts about the encoding, needed to prove Lemma \ref{ml} (our main lemma):
\begin{lem}\label{t6}
	\be
\item For all $k,l\in\N$ if $k \neq l$ then $\v l\hat h_2^W = \hat h_1\v\leq \v\neg k \hat h_2^W = \hat h_1\v$.
\item For all $n\in\N$ $\v n\hat h_2 = \hat h_1\v\leq \v \neg\neg F(n) \hat h_2^W = \hat h_1\v$.
\item For all $n,k\in\N$ if $k \neq F(n)$ then $\v n\hat h_2 = \hat h_1\v\leq \v\neg k \hat h_2^W = \hat h_1\v$.
\item $\neg\neg \bigvee_{n\in\N} \v F(n)\hat h_2^W = \hat h_1\v = \top$.
\item If for all $n\in\N$ if $k \neq F(n)$ then $\v \neg k \hat h_2^W = \hat h_1\v = \top$.

\ee
\end{lem}
\begin{proof}
\be
\item Assume that $k\neq l\in\N$. Then $\v l\hat h_2^W = \hat h_1\v \wedge \v k\hat h_2^W = \hat h_1\v$ = $\v l\hat h_2^W = \hat h_1\v \wedge \v k \hat h_2^W = \hat h_1\v \wedge \v k\neq l\v \leq \v \hat h_2^W = 0\v = \bot$, so $\v l \hat h_2^W = \hat h_1\v\leq \v\neg k \hat h_2^W = \hat h_1\v$.

\medskip

\item For $n\in \N$ let $A_n = \v n\hat h_2 = \hat h_1\v \wedge \v\neg F(n)\hat h_2^W =\hat h_1\v$. We claim that $A_n = \bot$, from this $\v n\hat h_2 = \hat h_1\v\leq \v \neg\neg F(n)\hat h_2^W =\hat h_1\v$ follows. Since $A_n\leq \v n \hat h_2 = \hat h_1\v$ they are pairwise disjoint. Also, for all $n\in\N$ $A_n\wedge U^n = \bot$, since $A_n\leq \v\neg F(n)\hat h_2^W = \hat h_1\v$ and $U^n\leq \v F(n)\hat h_2^W = \hat h_1\v$. From {\it 3.} and the fact that $U^k\leq \v k \hat h_2 = \hat h_1\v$ and $A_n \leq \v n \hat h_2 = \hat h_1\v$ follows that if $k\neq n$ then $U^k\wedge A_n=\bot$. So $A_n \vee (\bigvee_{k\in\N}U^k)$ is a disjoint union. Then from $\neg\bigvee_{n\in\N} U^n = \bot$ (see {\it 1.}) follows that $A_n = \bot$ as claimed.

\medskip

\item Assume $k \neq F(n)$.
 From {\it 8.} $\v F(n)\hat h_2^W = \hat h_1\v\leq \v\neg k \hat h_2^W = \hat h_1\v$, so $\v \neg\neg F(n)\hat h_2^W = \hat h_1\v\leq \v\neg\neg\neg k \hat h_2^W = \hat h_1\v$, that is $\v \neg\neg F(n)\hat h_2^W = \hat h_1\v\leq \v\neg k \hat h_2^W = \hat h_1\v$.
 By {\it 9.} $\v n\hat h_2 = \hat h_1\v\leq \v \neg\neg F(n) \hat h_2^W = \hat h_1\v$. From these $\v n\hat h_2 = \hat h_1\v\leq \v\neg k \hat h_2^W = \hat h_1\v$ as claimed.

\medskip

\item From $\neg\bigvee_{n\in \N}\v F(n)\hat h_2^W=\hat h_1\v=\bot$, $\neg\neg \bigvee_{n\in\N} \v F(n)\hat h_2^W = \hat h_1\v = \top$ follows. 

\medskip

\item  If for all $n\in\N$ if $k \neq F(n)$ then by {\it 10.} for all $n\in\N$  $\v n\hat h_2 =\hat h_1\v\leq \v\neg k \hat h_2^W =\hat h_1\v$, that is $\bigvee_{n\in\N} \v n\hat h_2 =\hat h_1\v\leq \v\neg k \hat h_2^W = \hat h_1\v$.  Then by {\it 11.} $\top = \neg\neg\bigvee_{n\in\N} \v n\hat h_2 = \hat h_1\v\leq\neg\neg\v \neg k \hat h_2^W = \hat h_1\v=\v \neg k\hat h_2^W =\hat h_1\v$ and the statement follows.
\ee
\end{proof}

\section{Coding $\N$}\label{ndef}

\nt In this section we recall Theorem $1$ from \cite{eszmjsl2} that,  using the $L$-formula $\psi_\N(x)$ below, gives us a definition of the set of positive natural numbers in our models.

\nt Let the variables $x$, $y$, $u$, $v$, $w$ etc. range over reals, $k$, $l$, $n$ range over natural numbers.
Let  $B(y)$ denote the L-formula $y = 0 \vee y \neq 0$ and let $\ph_\N(x,y,u,v) \equiv $
\[\neg x < 1 \wedge (\neg v = u \vee \neg xv = u
\rightarrow B(y)) \wedge \forall w [(\neg wv = u \rightarrow B(y))\rightarrow\]
\[ [(w < 1 \rightarrow B(y)) \wedge (w > 1 \rightarrow \exists w'(w \neq w' 
\vee \neg w'v = u + v \rightarrow B(y)))]].\]

\medskip

\nt Note that $x \neq y$ is defined as $x < y \vee y < x$ and  
$\neg x = y$, which is equivalent to
$\neg\neg x \neq y$, is
weaker intuitionistically than $x \neq y$.           
\medskip
\nt The first conjunct of the formula excludes the real numbers less than $1$, the second conjunct says that $1$ and $x$ are both NE-quotients of $u$ and $v$ with respect to $y$, the third one expresses that if a number $w$ is an NE-quotient bigger then $1$, then $w-1$ is also an NE-quotient.  This leads to the fact that $\psi_\N(x)\equiv \forall y\exists u\exists v\ph_\N(x,y,u,v)$ defines $\N$. One of the main results in \cite{eszmjsl2}, stated below as Theorem \ref{defN}, is that this fact can be proved in an intuitionistic metatheory. That leads to the possibility of proving undecidability of various intuitionistic theories without using models.

\nt The following sentences are used as axioms, they are true in the models of intuitionistic second-order arithmetic we have mentioned:  

\be
\item \label{nice1}
 $\forall y\exists u \exists v(\forall n\in \N (\neg nv=u\ar B(y)\wedge 
\neg v=0 \wedge 
\neg\neg \exists n\in\N\, (nv=u))$;
\item $\neg\forall y B(y)$.
\ee

\nt Note that if $y=0\vee y\not=0$ is true, then in 1. arbitrary  $u=v\neq 0$ work, so this sentence is true classically. 

\begin{thm}(From \cite{eszmjsl2}) \label{defN}
Let $\psi_\N(x)$ denote the $L$-formula $\forall y\exists u\exists v\ph_\N(x,y,u,v)$.
Then from the axioms and the properties of real numbers mentioned above and from the usual axioms of natural numbers $\exists k\in\N (x=k)\equiv \psi_\N(x)$ follows in two-sorted intuitionistic predicate calculus with equality. In particular the statement holds in our models: for all $h\in\g$, $\;\bigvee_{k\in\N} \v\hat h=k\v =\v \psi_\N(\hat h)\v $. \qed

\end{thm}

\section{Coding Second-Order Arithmetic}

\nt Let $\ph(\vec x, \vec S)$ be a second-order formula of the language $L'=\langle 1,+,\times\rangle$. Here $\vec x$ is a tuple of first-order variables, 
$\vec S$ is a tuple of second-order variables. Without loss of generality, we assume that $\ph$ does not contain any implications. $\ph_1(S/\es)$ denotes the formula obtained from $\ph$ by regarding $S$ as the empty set: replace all subformulas of $\ph$ of the form $x\in S$ where $x$ is a first-order variable with the (false) formula $\neg x=x$. 
For each second-order variable $S$ let $v_S$ be a new first-order variable, and let $y$ be a new first-order variable occuring only in the indicated places. The formula $\ph$ will be translated to 
$\tilde\ph(\vec x, \vec v_S, y, u)$, a first-order formula of the language of ordered rings. Here the free variables in $\vec x$ correspond to free first-order variables in $\ph$, $\vec v_S$ corresponds to free second-order variables in $\ph$, $y$ corresonds to $g\in\g$ above and the first-order variable $u$ to $h_1$, the "common part" of the pairs of reals in the model encoding sets of natural numbers. $\tilde\ph$ is defined inductively as follows ($\tilde{\ph}$ may contain other variables than the ones indicated):

\be[label=(\roman*)]
\item If $\ph$ is first-order atomic, then $\tilde\ph\equiv\neg\ph\ar y\neq 0$;
\medskip
\item $\widetilde{x\in S}\equiv \neg xv_S=u\ar y\neq 0$;
\medskip
\item $\widetilde{\ph_1\circ \ph_2}\equiv\tilde\ph_1\circ\tilde\ph_2$ where $\circ=\wedge$, $\vee$;
\medskip
\item $\widetilde{\neg\ph_1}\equiv\tilde\ph_1 \ar y\neq 0$;
\medskip
\item $\widetilde{\exists x\ph_1(x)}\equiv\exists x(\psi_\N(x)\wedge\tilde\ph_1(x))$;
\medskip
\item $\widetilde{\forall x\ph_1(x)}\equiv\forall x(\psi_\N(x)\ar\tilde\ph_1(x))$;
\medskip
\item $\widetilde{\exists S\ph_1(S)}\equiv\widetilde{\ph_1(S/\es)} \vee \exists v_S\exists u\;\tilde\ph_1(v_S,u)$;
\medskip
\item $\widetilde{\forall S\ph_1(S)}\equiv\forall v_S\forall u\;\tilde\ph_1(v_S,u)$.
\ee 

\medskip

\begin{de}
	Let $U\in\h_1$. An element $C\in \h_1$ is maximal in $U$ if $C<U$ and for any $C'\in \h_1$ if $C\leq C'\leq U$ then either $C'=C$ or $C'=U$.
\end{de}

\begin{lem}\label{compl0}
	Let $A<\top$ and $M$ be maximal. If $A<M\ar A$, then $A$ is maximal in $M\ar A$.
\end{lem}
\begin{proof}
	Let $A\leq C\leq M\ar A$. If $M=M\wedge C$, then $C\leq M$, so since $C\leq M\ar A$, $C\leq A$ and $C = A$ follows. Otherwise $M < M\vee C$. Then, since $M$ is maximal by assumption, $M\vee C = \top$, so 
	$M \ar A = (M\ar A)\wedge (M\vee C) = ((M \ar A)\wedge M)\vee ((M \ar A)\wedge C) \leq A\vee C = C,$ so $C = M\ar A$ and we are done. 
\end{proof}

\nt In the next lemmas let $g$ be a fixed element of $\g$ such that $W$ is the set of NE-quotients of $h_1,h_2^W$ with respect to $\v\hat g\neq 0\v$, let $A_g = \v\hat g\neq 0\v$ and let $C_g = \v \zeta (\hat g)\v$ where  $\zeta(x)$ is the $L$-formula $\forall y((y\not= 0\ar x\not= 0)\vee y\not= 0)$. The next lemma shows that $C_g$ is the supremum of the elements $A_g$ is maximal in.
\medskip

\begin{lem}\label{maxdef2}
	\be
	\item If $A_g$ is maximal in $B$ for some $g\in \g$, then $B\leq C_g$.
	\item Let $A_g < C_g$ and let $\c=\{C\;|\; A_g \mbox{ is maximal in } C\}$. Then $\bigvee \c=C_g$.
	
	\ee 
\end{lem}

\begin{proof}
	\be
	\item
	Let $h\in\g$ arbitrary, $A = \v \hat h\neq 0\v$. We have to show that $B\leq (A\ar A_g)\vee A$.  Since $A_g < B$ is maximal, either $A_g = (A_g \vee A) \wedge B$, or $(A_g\vee A)\wedge B = B$. In the first case 
	$A_g = (A_g \vee A) \wedge B = (A_g\wedge B)\vee(A\wedge B) = A_g\vee(A\wedge B)$, so $A\wedge B\leq A_g$ and then  $B\leq A\ar A_g$, so $B\leq (A\ar A_g)\vee A$. In the second case $B = (A_g\vee A)\wedge B = (A_g \wedge B)\vee(A\wedge B)  = A_g\vee(A\wedge B)\leq (A\ar A_g) \vee A$  and we are done.  
	\item By part {\it 1.} $\bigvee \c\leq C_g$. Assume that $C_g\not\leq \bigvee \c$. Then there is a complemented $D\in\h_1$ such that $D\leq C_g$ and $D\not\leq\bigvee \c$. From $D\not\leq\bigvee \c$ 
$\neg D\vee \bigvee\c <\top$ follows, so by Definition \ref{nice} {\it 3.} there is a maximal element $M$ such that $\neg D\vee \bigvee\c \leq M$. There is $h\in\g$ such that $M=\v \hat h\neq 0\v$. If $A_g = M\ar A_g$, then $D\leq C_g\leq (M\ar A_g)\vee M = A_g\vee M$, so $\top = D\vee \neg D\leq A_g\vee M$, but $A_g\leq \bigvee \c\leq M$, so $M=\top$ follows, a contradiction. So $A_g<M\ar A_g$ and by Lemma \ref{compl0} $A_g$ is maximal in  $M\ar A_g$. Thus by part {\it 1.}  $M\ar A_g \leq C_g$, so $M\ar A_g\in \c$ and $M\ar A_g\leq \bigvee\c\leq M$. Then $M\ar A_g\leq A_g$, a contradiction.
	\ee
\end{proof}

\begin{lem}	\label{maxdef3}
	$C = \bigwedge\{B\in\h_1\;|\;B \hbox{ is maximal }\}=\bot$.
\end{lem}
\begin{proof}
	Suppose that $C>\bot$ and let $D<C$ be a complemented element. Then $\neg D$ is contained in a maximal element $M\neq \top$, so $\top = D\vee\neg D \leq C\vee\neg D \leq M$, a contradiction.  
	\end{proof}
\begin{lem}\label{fst}
	Using the notation above, for each second order $L'$-formula $\ph$, 	
	$A_g\leq \v\tilde{\ph}(\hat g)\v$.
\end{lem}
\begin{proof}
	By formula induction.
\end{proof}

\nt To further simplify the notation, from now on the constants corresponding to elements of $\g$ will lose their hats. 

\begin{lem}\label{ml} Let $\ph(\vec x, \vec S)$ be a second-order $L'$-formula, $\vec a$ be a tuple of positive integers, and $\vec W$ be a tuple of subsets of $\N.$ Let $B$ be an arbitrary element such that $A_g$ is maximal in $B$. Using the notation of Definition \ref{maindef} ($\tilde{\ph}$ may contain other parameters than the ones indicated):
\be
\item If ${\mathbb N^+}\models\ph[\vec a, \vec W]$ then $\v\tilde\ph[\vec a, \vec h_2^W, g, h_1]\v \geq B$.
\item If ${\mathbb N^+}\not\models\ph[\vec a, \vec W]$ then $\v\tilde\ph[\vec a, \vec h_2^W, g, h_1]\v\leq A_g$. 
\item Let $h'_2, h'_1$ be an arbitrary pair of elements of $\g$,

\nt let $W = \{ k\in \N \;|\; \v\neg kh_2' = h_1'\v\ar A_g \geq B\}$, $h_2^{W}$ the element of $\g$ corresponding to $W$, then if $W\neq\es$,
 $$\v\tilde\ph[h_2', g, h_1']\v \geq B\Leftrightarrow\v\tilde\ph[h_2^W, g, h_1]\v \geq B$$ 
 $$\v\tilde\ph[h_2', g, h_1']\v \leq A_g\Leftrightarrow\v\tilde\ph[h_2^W, g, h_1]\v \leq A_g$$ 
Ie. each element $h'_2$ of $\g$ can be regarded as  $h_2^W$ for an appropriate subset $W\subseteq\N$. 
\ee

\end{lem}

\begin{proof} 
By formula induction. 
\be[label=(\roman*)]
\item If $\ph$ is first-order atomic then $\v\ph[\vec a, \vec h_2^W, g, h_1]\v = \v\neg\ph\v\ar A_g$. If  $\N\models\ph$ then $\v\neg \ph\v = \bot$ and $\v\neg\ph\v\ar A_g = \top$. If  $\N\not\models\ph$, then  $\v\neg \ph\v = \top$ and $\v\neg\ph\v\ar A_g = A_g$. Finally statement {\it 3.} holds, since $\tilde\ph$ does not contain the variable $v_S$.

\item  If $\ph$ is second-order atomic, that is of the form  ${x\in S}$, $\widetilde{x\in S}\equiv\neg xv_S=u\ar y\neq 0$. In this case $\v\ph[\vec a, \vec h_2^W, g, h_1]\v = \v\neg ah_2^W= h_1\v\ar A_g$.

Statement {\it 1.} follows from Lemma \ref{t5}.4: if $a\in W$, then $\v\neg ah_2^W= h_1\v\leq A_g$, so $\v\neg ah_2^W= h_1\v\ar A_g = \top \geq B$.

\nt For statement {\it 2.} assume that ${\mathbb N^+}\not\models a\in W$. 
 It is enough to show that $\v\neg a h_2^W=h_1\v = \top$. First assume that $W\neq\es$ and let $F:\N\to W$ be the surjection corresponding to $W$. Then $\forall n\in \N F(n)\neq a$, so by Lemma \ref{t6}.3  $\forall n\in\N$ $\v n h_2 = h_1\v\leq \v\neg a h_2^W=h_1\v$, so $\bigvee_{n\in \N}  \v n h_2 = h_1\v\leq \v\neg a h_2^W=h_1\v$. Using Lemma \ref{t6}.4, $\top = \neg\neg\bigvee_{n\in \N} \v  n h_2 = h_1\v \leq \neg\neg\v\neg a h_2^W=h_1\v = \v\neg a h_2^W=h_1\v$.

\nt If $W = \es$ then $\v\neg a h_2^W=h_1\v = \top$ by Lemma \ref{es}.

\nt For statement {\it 3.}, if $a\in W$ then by statement {\it 1.} $\v\neg a h_2^W=h_1\v\ar A_g \geq B$. Also, by the definition of $W$, $\v\neg a h_2'=h_1'\v\ar A_g \geq B$.

If $a\not \in W$ then $\v\neg a h_2^W=h_1\v = \top$ by Lemma \ref{t6}.5, so $\v\neg a h_2^W=h_1\v\ar A_g = A_g$. By the definition of $W$, $\v\neg ah_2' = h_1'\v\ar A_g\not\geq B$ so, since $A_g$ is maximal in $B$, $\v\neg ah_2' = h_1'\v\ar A_g \leq A_g$ and we are done.

\item If $\ph\equiv \ph_1\wedge \ph_2$ a conjunction, then $\widetilde{\ph_1\wedge \ph_2}\equiv\tilde\ph_1\wedge\tilde\ph_2$. For statement {\it 1.} if  ${\mathbb N^+}\models\ph_1\wedge\ph_2$, then ${\mathbb N^+}\models\ph_1$ and ${\mathbb N^+}\models\ph_2$. By the inductive hypothesis $\v\tilde\ph_1\v \geq B$ and $\v\tilde\ph_2\v \geq B$, the statement follows. For statement {\it 2.} if ${\mathbb N^+}\not \models\ph_1\wedge\ph_2$ then ${\mathbb N^+}\not \models\ph_1$ or ${\mathbb N^+}\not\models\ph_2$. Let us assume that ${\mathbb N^+}\not \models\ph_1$. Then by the inductive hypothesis $\v\tilde\ph_1\v \leq A_g$. From this  $\v\tilde\ph\v \leq A_g$. Statement {\it 3.} again easily follows from the inductive hypothesis and the maximality of $A_g$.
 
\item If $\ph\equiv \ph_1\vee \ph_2$ a disjunction, then $\widetilde{\ph_1\vee \ph_2}\equiv\tilde\ph_1\vee\tilde\ph_2$. This case is similar to the previous one.

\item If $\ph\equiv \neg\ph_1$ a negation, then $\widetilde{\neg\ph_1}\equiv\tilde\ph_1 \ar y\neq 0$. Let us assume that ${\mathbb N^+}\models\neg\ph_1$. By the inductive hypothesis $\v\tilde\ph_1\v \leq A_g$, so  $\v\tilde\ph_1\v \ar A_g = \top \geq B$. If ${\mathbb N^+}\not\models\neg\ph_1$, that is ${\mathbb N^+}\models\ph_1$, then $\v\tilde\ph_1\v \geq B$. If $\v\tilde \ph_1\v\ar A_g\geq B$, then $B\leq (\v\tilde\ph_1\v \wedge (\v\tilde \ph_1\v\ar A_g)\leq A_g$, so $B\leq A_g$, a contradiction. From this $\v\tilde \ph_1\v\ar A_g\not\geq B$ and by the maximality of $A_g$, $\v\tilde \ph_1\v\ar A_g\leq A_g$. 

\item If $\ph\equiv \exists x\ph_1(x)$ starts with a first-order existential quantifier, then $\widetilde{\exists x\ph_1(x)}\equiv\exists x(\psi_\N(x)\wedge\tilde\ph_1(x))$. Assume first that $\N\models \exists x \ph_1(x)$. Then $\N\models\ph_1(a)$ for some $a\in\N$ and $\v\psi_{\N}(a)\v\geq \v a=a \v=\top$. By the inductive hypothesis $\v\tilde\ph_1(a)\v\geq B$, from these statement {\it 1.} follows. If $\N\not\models \exists x \ph_1(x)$, then for all $a\in\N$ $\;\N\not\models\ph_1(a)$ and by the inductive hypothesis $\v\tilde\ph_1(a)\v\leq A_g$. Let $h\in\g$ arbitrary. Then by Theorem \ref{defN}. $\v\psi_{\N}(h)\v=\;\bigvee_{k\in\N} \v h=k\v$, so  $\v\psi_{\N}(a)\wedge\tilde\ph_1(a)\v = \bigvee_{k\in\N} (\v h=k\v \wedge \v\tilde\ph_1(h)\v) \leq  \bigvee_{k\in\N} (\v\tilde\ph_1(k)\v) \leq A_g$ and statement {\it 2.} follows. For statement {\it 3.}, since 
$A_g$ is maximal in $B$, it is enough to prove that  
 $$\v\exists x(\psi_\N(x)\wedge\tilde\ph_1(x,h_2', g, h_1'))\v \geq B$$
$$\Leftrightarrow$$
$$\v\exists x(\psi_\N(x)\wedge\tilde\ph_1(x,h_2^W, g, h_1))\v \geq B.$$
\nt If $\v\exists x(\psi_\N(x)\wedge\tilde\ph_1(x,h_2', g, h_1'))\v \geq B$ then there is $u\in\g$ such that $\v\psi_\N(u)\wedge\tilde\ph_1(u,h_2', g, h_1'))\v \geq B$.  From this $$\bigvee_{k\in\N}(\v u=k\v\; \wedge\;\v\tilde\ph_1(u,h_2', g, h_1')\v) \geq B$$ by Theorem \ref{defN}, so for some $k\in\N$ $\;\v u=k\v\; \wedge\;\v\tilde\ph_1(u,h_2', g, h_1')\v \geq B$. 
From this by the inductive hypothesis $\;\v u=k\v\; \wedge\;\v\tilde\ph_1(u,h_2^W, g, h_1)\v \geq B$ and $\v\exists x(\psi_\N(x)\wedge\tilde\ph_1(x,h_2^W, g, h_1))\v \geq B$ follows. The other direction is similar.

\item If $\ph\equiv \forall x\ph_1(x)$ starts with a first-order universal quantifier, then $\widetilde{\forall x\ph_1(x)}\equiv\forall x(\psi_\N(x)\ar\tilde\ph_1(x))$. Similar to the previous case.

\item If $\ph\equiv \exists S\ph_1(S)$ starts with a second-order existential quantifier, then $\widetilde{\exists S\ph_1(S)}\equiv\widetilde{\ph_1(S/\es)} \vee \exists v_S \exists u(\tilde\ph_1(v_S, u))$. 

Let us assume that $\N\models\exists S\ph_1(S)$, so $\N\models \ph_1(W)$ for some $W\subseteq\N$. If $W = \es$, $\v\widetilde{\ph_1(S/\es)}\v\geq B$ by the inductive hypothesis. If $W\neq\es$, by the inductive hypothesis $\v\tilde\ph_1(h_2^W,h_1)\v\geq B$, so $\v\exists v_S\exists u \; \tilde\ph_1(v_S,u)\v\geq B$, that is {\it 1.} follows. If $\N\not\models\exists S\ph_1(S)$ then for all $W\subseteq\N$, $\N\not\models\ph_1(W)$, and $\v\tilde\ph_1(h_2^W,h_1)\v\leq A_g$. For every pair $h'_2, h_1'$ in $\g$ we have to show that  $\v\tilde\ph_1(h'_2,h_1')\v\leq A_g$. By statement {\it 3.} applied to $\ph_1$, for some $W\subseteq\N$ $\v\tilde\ph_1(h'_2,h_1')\v \leq A_g$ if and only if $\v\tilde\ph_1(h^W_2,h_1)\v \leq A_g$ and statement {\it 2.} follows.
 Using the inductive hypothesis statement {\it 3.} is immediate, since $\widetilde{\exists S\ph_1(S)}$ does not contain $v_s$ and $u$ free.
 
\item If $\ph\equiv \forall S\ph_1(S)$ starts with a second-order universal quantifier, then $\widetilde{\forall S\ph_1(S)}\equiv\forall v_S\forall u\;\tilde\ph_1(v_S,u)$. 
Let us assume that $\N\models\forall S\ph_1(S)$, so $\N\models \ph_1(W)$ for all $W\subseteq\N$. By the inductive hypothesis $$\v\tilde\ph_1(h_2^W,h_1)\v\geq B$$ If $h_1',h_2'\in\g$ are arbitrary, apply statement {\it 3.} to $\ph_1$. There is some $W\subseteq\N$ such that $\v\tilde\ph_1(h'_2,h_1')\v\geq B$ if and only if $\v\tilde\ph_1(h^W_2,h_1)\v \geq B$. From these statement {\it 1.} follows. If $\N\not\models\forall S\ph_1(S)$ then for some $W\subseteq\N$, $\N\not\models\ph_1(W)$, and $\v\tilde\ph_1(h_2^W,h_1)\v\leq A_g$ by the inductive hypothesis. From this statement {\it 2.} follows.
Again, using the inductive hypothesis, statement {\it 3.} is immediate.
\end{enumerate}
\end{proof} 

\nt Recall that $\zeta(y)$ is the $L$-formula $\forall z((z\not= 0\ar y\not= 0)\vee z\not= 0)$.

\begin{thm}\label{inter}
Let $\ph$ be a second order $L'$-sentence, 
$\hat\ph \equiv \forall y \;(\zeta(y)\ar \tilde\ph(y))$. 
\be
\item If ${\mathbb N^+}\models\ph$, then $\v\hat\ph\v = \top$.
\item If ${\mathbb N^+}\not\models\ph$, then $\v\hat\ph\v = \bot$.
\ee
\end{thm} 
\begin{proof}
	\be
	\item If ${\mathbb N^+}\models\ph$. Let $g\in\g$ arbitrary, we have to show that $C_g\leq \v\tilde{\ph}[g]\v$. If $A_g=C_g$, then the statement follows from Lemma \ref{fst}. By Lemma \ref{ml}.1. $\v\tilde{\ph}[g]\v \geq B$ for every $B$ with $A_g$ being maximal in $B$. By Lemma \ref{maxdef2}.1. if $A_g$ is maximal in $B$, then $B\leq C_g$, so we can apply Lemma \ref{maxdef2}.2. to get $\v\tilde{\ph}[g]\v \geq \bigvee\{C\leq C_g\;|\; A_g \mbox{ is maximal in } C\} = C_g $.
	\item If ${\mathbb N^+}\not\models\ph$, then by Lemma \ref{ml}.2. for all $g\in\g$, $\v\tilde{\ph}[g]\v \leq A_g$. Let $\g_0 = \{g\in\g\;|\; A_g \hbox{ is maximal } \}$. For any $h\in\g$ and $g\in\g_0$, since $A_g$ is maximal, $A_h\vee A_g = A_g$, or $A_h\vee A_g = \top$. In the first case $A_h\leq A_g$, so $A_h\ar A_g = \top$ and $(A_h\ar A_g)\vee A_h = \top$ follows. In the second case $\top = A_h\vee A_g\leq A_h\vee(A_h\ar A_g)$ so in both cases $(A_h\ar A_g)\vee A_h = \top$. Since $h$ was an arbitrary element, if $A_g$ is maximal, $C_g = \top$ and $C_g\ar \v\tilde{\ph}[g]\v \leq C_g\ar A_g = A_g$. So $\v\hat\ph\v = \bigwedge_{g\in\g}(C_g\ar \v\tilde{\ph}[g]\v)\leq \bigwedge_{g\in\g_0}(C_g\ar A_g) = \bigwedge_{g\in\g_0}A_g$. By Lemma \ref{maxrng} each maximal $B\in\h_1$ is of the form $A_g$ for some $g\in\g$, so 
	$\v\hat\ph\v\leq \bigwedge\{B\in\h_1\;|\;B \hbox{ is maximal }\}$ and by Lemma \ref{maxdef3}, $\v\hat\ph\v = \bot$ follows.
	\ee
\end{proof}

\nt Now we can restate and prove our main result.

\begin{thm}
	True second-order arithmetic can be interpreted in the real-algebraic structure of models of intuitionistic analysis built on nice Heyting algebras of height $\omega$.
\end{thm}
\begin{proof}
	In the proofs of the statements (including Theorem \ref{defN} cited from \cite{eszmjsl2}) leading to Theorem \ref{inter}, only properties of nice Heyting algebras of height $\omega$ were used, interpretability follows.
\end{proof}

\bibliographystyle{unsrt}
\bibliography{soatmira.bib}

\end{document}